\documentclass[a4paper,10pt]{article}

\usepackage[utf8]{inputenc}
\usepackage{amsmath,amssymb,amsthm}
\usepackage[colorlinks, citecolor=blue]{hyperref}

\newtheorem{theorem}{Theorem}[section]
\newtheorem{lemma}[theorem]{Lemma}
\newtheorem{proposition}[theorem]{Proposition}

\newcommand{\R}{\mathbb{R}}
\newcommand{\C}{\mathbb{C}}

\newcommand{\lie}[1]{\mathfrak{#1}}
\newcommand{\g}{\lie{g}}
\newcommand{\gl}{\lie{gl}}
\newcommand{\GL}{\mathrm{GL}}

\DeclareMathOperator{\ric}{ric}
\DeclareMathOperator{\Ric}{Ric}
\DeclareMathOperator{\ad}{ad}
\DeclareMathOperator{\End}{End}
\DeclareMathOperator{\Tr}{tr}

\newcommand{\hook}{\lrcorner\,}
\newcommand{\Span}[1]{\operatorname{Span}\left\{#1\right\}}
\newcommand{\id}{\mathrm{Id}}

\title{Nilpotent Lie groups without an Einstein metric}
\author{Diego Conti}

\begin{document}
\maketitle

\begin{abstract}
On a nilpotent Lie group, the existence of a left-invariant pseudo-Riemannian Einstein metric with nonzero scalar curvature implies that every derivation has trace zero. We show that the converse does not hold: in every dimension $\geq 8$, we construct a characteristically nilpotent Lie algebra that does not admit Einstein metrics of any signature with nonzero scalar curvature.
\end{abstract}

A left-invariant metric on a Lie group is determined by a nondegenerate scalar product on its Lie algebra $\g$. The Levi-Civita connection and its Ricci tensor are then tensors on the Lie algebra, and the Einstein condition reduces to proportionality of two bilinear forms on $\g$, the metric and the Ricci tensor; for an Einstein metric, the scalar curvature is a constant that detects whether the Ricci tensor is zero. It is a theorem of Milnor that nilpotent Lie algebras do not admit Riemannian Einstein metrics of nonzero scalar curvature \cite[Theorem~2.4]{Milnor1976}. This is no longer true in general signature, as we discovered in a joint paper with Rossi \cite{Conti_Rossi_2019}. In fact, the Riemannian machinery that produces nilsolitons and Einstein solvmanifolds \cite{Lauret2001,Nikolayevsky2011} can be adapted to this setting to produce examples in abundance \cite{Conti_Rossi_2020}.

The Ricci operator $\Ric$ has a variational interpretation in terms of the action of $\GL(k,\R)$ on the space of brackets on $\R^k$, where $k=\dim\g$: for any $X\in\gl(k,\R)$, $\Tr(\Ric\circ X)$ is up to a factor the derivative at zero of the scalar curvature as the bracket moves along $\exp tX$ \cite[Theorem~3.8]{Conti_Rossi_2019}. Since automorphisms leave the bracket unchanged, this implies that an Einstein metric of nonzero scalar curvature can only exist if every derivation has trace zero. 

It is natural to ask if the converse holds, namely if every nilpotent Lie algebra with all derivations of zero trace admits a pseudo-Riemannian Einstein metric with nonzero scalar curvature; a version of this question was asked in \cite[Question~3.6]{Conti_Rossi_2019b}. It turns out that the answer depends on the dimension. In dimension 6 and lower, the answer is positive by lack of candidates, as every nilpotent Lie algebra admits a derivation of nonzero trace (\cite[Theorem~4.3]{Conti_Rossi_2019}). In dimension 7, the nilpotent Lie algebras with all derivations of trace zero are listed in \cite[Table~1]{Conti_Rossi_2019}, and each of them admits an Einstein metric with nonzero scalar curvature; for one Lie algebra a metric is constructed in \cite{FernandezFreibertSanchez}, and we will present a construction for the remaining ones in separate work \cite{Conti2027}. 

The answer to our motivating question becomes negative in dimension 8 and higher; proving it is the objective of this paper. The ingredients are an obstruction based on the variational interpretation of the Ricci tensor and an ansatz. 

The obstruction arises by viewing the Lie bracket as an element $\mu\in(\Lambda^2\R^k)^*\otimes\R^k$; for a metric $g$ on $\R^k$, the scalar curvature is $-\frac12\langle \mu,\mu\rangle_g$, and the Ricci operator satisfies
\[
\Tr(\Ric\circ X)=\tfrac12\langle X\cdot\mu,\mu\rangle_g,\quad X\in\gl(k,\R).
\]
If $g$ is Einstein with nonzero scalar curvature, up to a normalization we can assume $\Ric=\frac12\id$; hence, $f(\nu)=\langle\mu,\nu\rangle_g$ is a functional on the space of brackets satisfying
\begin{equation}
\label{eqn:L_g}
f(X\cdot \mu)=\Tr(X),\quad X\in\gl(k,\R).
\end{equation}
The ansatz amounts to considering nilpotent Lie algebras with an abelian ideal $I$ of codimension two; writing $\R^k=I\oplus P$, the bracket $\mu$ belongs to $\Lambda^2P^*\otimes I+P^*\otimes I^*\otimes I$. A functional on this space can be identified with a pair $(\phi,F)$, where $\phi\in I^*$ and $F\in P\otimes \End I$; the conditions corresponding to \eqref{eqn:L_g} translate into conditions on the pair $(\phi,F)$, which are \ref{item:one}--\ref{item:three} in Section~\ref{sec:ideal}.

On the other hand, the ansatz also puts constraints on functionals of the form $\nu\mapsto\langle\mu,\nu\rangle_g$. Let $\{x^*,y^*\}$ be a basis of $P^*$. If $g$ is nondegenerate on $I$ and $P=I^\perp$, then $F_{x^*}$ and $F_{y^*}$ are adjoints of commuting endomorphisms of $I$, so they commute. In general, $g$ may be degenerate on $I$, and we obtain a weaker condition: we prove that, if $P$ is chosen appropriately, $\phi$ vanishes on the image of $[F_{x^*},F_{y^*}]$, and if $F_{x^*}$ and $F_{y^*}$ do not commute, then $\phi\circ F_{x^*}$ and $\phi\circ F_{y^*}$ are linearly dependent. 

We show that these constraints contradict \ref{item:one}--\ref{item:three} for specific Lie algebras obtained as successive semidirect products $(\R^{n+3}\rtimes\R )\rtimes \R$, with $n\geq3$ arbitrary. These Lie algebras are characteristically nilpotent (see \cite{DixmierLister1957}), in the sense that every derivation is nilpotent; in particular, derivations have trace zero. This shows that for every dimension greater than $7$ there exist characteristically nilpotent Lie algebras without an Einstein metric of nonzero scalar curvature, answering \cite[Question~3.6]{Conti_Rossi_2019b} in the negative.

\medskip
\noindent\textbf{Acknowledgments}. The author acknowledges Gruppo Nazionale per le Strutture Algebriche, Geometriche e le loro Applicazioni (GNSAGA) of Istituto Nazionale di Alta Matematica (INdAM), the MIUR Excellence Department Project CUP I57G22000700001 awarded to the Department of Mathematics, University of Pisa, and the ChatGPT for Academic Researchers programme.

\section{Einstein metrics and the trace}
\label{sec:trace}
In this section we recall the formula for the Ricci tensor of a metric on a nilpotent Lie algebra and derive a necessary condition for the existence of an Einstein metric with nonzero scalar curvature. 

Let $\g$ be a real nilpotent Lie algebra. We denote its Lie bracket by $\mu\colon\Lambda^2\g\to\g$, or $\mu\in\Lambda^2\g^*\otimes\g$, and by $d$ the exterior derivative on $\Lambda\g^*$. By a metric on $\g$ we mean a nondegenerate symmetric bilinear form $g$ of any signature; this defines a left-invariant pseudo-Riemannian metric on Lie groups with Lie algebra $\g$. We denote the scalar products induced by $g$ on tensors by $\langle,\rangle_g$, omitting the subscript when the metric is clear from the context; on forms, we normalize them so that $u^\flat\wedge\cdot$ is the adjoint of $u\hook\cdot$. The Ricci tensor of $g$ is given by
\begin{equation}
\label{eqn:ricci}
2\ric(u,v)=\langle du^\flat,dv^\flat\rangle-\langle\ad u,\ad v\rangle,\qquad u,v\in\g
\end{equation}
(\cite[Proposition~2.1]{Conti_Rossi_2019}). We will consider the Einstein condition in the normalized form, 
\[\ric=\frac12g;\]
any Einstein metric of nonzero scalar curvature takes this form after multiplication by a constant (possibly reversing the signature).

The action of $\End(\g)$ on $\Lambda^2\g^*\otimes\g$ is given by
\[
(X\cdot\mu)(u,v)=X[u,v]-[Xu,v]-[u,Xv],\qquad u,v\in\g,
\]
and $X$ is a derivation when $X\cdot\mu=0$.

Let 
\[\mathcal{L}_\g=\left\{f\colon \Lambda^2\g^*\otimes\g\to\R \mid f(X\cdot \mu)=\Tr X \text{ for all } X\in\End(\g)\right\}.\]
This space is nonempty if and only if all derivations of $\g$ have trace zero: indeed, $f\colon(\End(\g)\cdot\mu)\to \R$ as in the definition of $\mathcal L_\g$ exists if and only if $\Tr X=0$ whenever $X\cdot\mu=0$, i.e. $X$ is a derivation. The existence of an Einstein metric of nonzero scalar curvature is a stronger condition, requiring that $\mathcal L_\g$ contain a specific element induced by the metric.

For a metric $g$ on $\g$, let $f_g(\nu)=\langle\nu,\mu\rangle_g$ for $\nu$ in $\Lambda^2\g^*\otimes\g$; thus,
\begin{equation}
\label{eqn:ellg}
f_g(\omega\otimes z)=-\langle\omega,dz^\flat\rangle,\qquad \omega\in\Lambda^2\g^*,\quad z\in\g.
\end{equation}
\begin{proposition}
\label{prop:trace}
Let $g$ be a metric on a real nilpotent Lie algebra $\g$ such that $2\ric=g$. Then $f_g$ belongs to $\mathcal{L}_\g$.
\end{proposition}
\begin{proof}
Both sides of $f_g(X\cdot\mu)=\Tr X$ are linear in $X$, and $\End(\g)$ is spanned by the endomorphisms $u^\flat\otimes v$, with $u$, $v$ in $\g$. For $X=u^\flat\otimes v$, we have
\[
X\cdot\mu=-du^\flat\otimes v-u^\flat\wedge\ad v.
\]
By~\eqref{eqn:ellg}, the first term contributes $\langle du^\flat,dv^\flat\rangle$ to $f_g(X\cdot\mu)$. For the second term, observe that the contraction of $\mu$ with $u$ is $\ad u$; thus, $\langle u^\flat\wedge\ad v,\mu\rangle=\langle\ad v,\ad u\rangle$. By~\eqref{eqn:ricci},
\[
f_g(X\cdot\mu)=\langle du^\flat,dv^\flat\rangle-\langle\ad u,\ad v\rangle=2\ric(u,v)=g(u,v)=\Tr X.\qedhere
\]
\end{proof}

\section{Lie algebras with a codimension two abelian ideal}
\label{sec:ideal}
We now fix a specific class of Lie algebras, admitting an abelian ideal $I$ of codimension two, and study first the space $\mathcal L_\g$, then the element $f_g$ associated to a metric. Combining the two descriptions gives the necessary conditions for $f_g$ to lie in $\mathcal L_\g$ which will be used in the next section to prove that an Einstein metric does not exist.

Let $\g$ be a nilpotent Lie algebra with an abelian ideal $I$ of codimension two. Since $\g/I$ is nilpotent of dimension two, it is abelian, so $I$ contains $[\g,\g]$. Let $P$ be a complement of $I$ in $\g$ with a basis $\{x,y\}$;
the annihilator of $I$ is identified with $P^*$, which has a basis $\{x^*,y^*\}$  dual to $\{x,y\}$. We set
\[
A_u=\ad u|_I,\quad u\in P,\qquad w=[x,y], \quad U=A_xI+A_yI.
\]
The endomorphisms $A_x$ and $A_y$ of $I$ commute by the Jacobi identity, because $w$ lies in $I$ and $I$ is abelian.

Let
\[V_I=\left\{\nu\colon\Lambda^2\g\to\g\mid \nu(\Lambda^2\g)\subset I, \nu(\Lambda^2I)=0\right\};\]
by construction, the bracket $\mu$ belongs to $V_I$. The splitting $\g=P\oplus I$ gives
\[
V_I\cong(\Lambda^2 P^*\otimes I)\oplus(P^*\otimes\End I).
\]
By the trace pairing on $\End I$, each $f\in V_I^*$ determines a unique $\phi$ in $I^*$ and a unique linear map $F\colon P^*\to\End I$ such that
\begin{equation}
\label{eqn:components}
f((x^*\wedge y^*)\otimes q)=\phi(q),\qquad f(\beta\otimes T)=\Tr(TF_\beta)
\end{equation}
for $q\in I$, $\beta\in P^*$ and $T\in\End I$; $\phi$ depends on $x\wedge y$. Define
\[
[A,F]\colon P\otimes P^*\to\End I, \quad (u\otimes\beta)\mapsto [A_u,F_\beta],
\]
and denote by $[A,F]_\id$ the image of $\id_P$, i.e. the contraction on the first two indices. If $X$ preserves $I$, then $X\cdot\mu$ lies in $V_I$. In particular, for $f\in\mathcal L_\g$ the following lemma applies to $f|_{V_I}$.
\begin{lemma}
\label{lemma:linear}
Given $f\in V_I^*$, let $\phi,F$ be as in \eqref{eqn:components}. Then $f$ satisfies the identity $f(X\cdot\mu)=\Tr X$ for every endomorphism $X$ of $\g$ preserving $I$ if and only if
\begin{enumerate}
\renewcommand{\theenumi}{\textup{(L\arabic{enumi})}}
\renewcommand{\labelenumi}{\theenumi}
\item \label{item:one}$\phi|_U=0$;
\item \label{item:two}  $[A,F]_{\id}=\id_I-\phi\otimes w$;
\item \label{item:three}$\Tr(A_uF_\beta)=-(1+\dim I)\beta(u)$ for all $u\in P$, $\beta\in P^*$.
\end{enumerate}
\end{lemma}
\begin{proof}
By linearity, it suffices to test the identity  for $X$ in $P^*\otimes I$, $I^*\otimes I$, and $P^*\otimes P$.

If $X$ is in $P^*\otimes I$, then $X$ is traceless, $(X\cdot\mu)(x,y)=A_yXx-A_xXy$, and $X\cdot\mu$ vanishes on $x\wedge I$ and $y\wedge I$. Thus, the identity reads $\phi(A_yXx-A_xXy)=0$; since $Xx$ and $Xy$ are arbitrary elements of $I$, this means that $\phi$ vanishes on $U$.

If $X$ is in  $I^*\otimes I$, then $X\cdot\mu$ maps $x\wedge y$ to $Xw$ and $u\wedge q$ to $[X,A_u]q$ for $u$ in $P$ and $q$ in $I$. Since the trace of $[X,A_u]F_\beta$ equals the trace of $X[A_u,F_\beta]$, the identity reads
\[
\Tr X=\Tr\Bigl(X\bigl(\phi\otimes w+[A_x,F_{x^*}]+[A_y,F_{y^*}]\bigr)\Bigr).
\]
The restriction of $X$ to $I$ is an arbitrary endomorphism of $I$, so this is equivalent to~\ref{item:two}.

If $X=\beta\otimes u$ in  $P^*\otimes P$, then $X$ has trace $\beta(u)$, and $X\cdot\mu$ maps $x\wedge y$ to $-\beta(u)w$ and $v\wedge q$ to $-\beta(v)A_uq$ for $v$ in $P$ and $q$ in $I$. Thus, the identity reads
\[
\beta(u)=-\beta(u)\phi(w)-\Tr(A_uF_\beta).
\]
Taking the trace of \ref{item:two}, we see that $\phi(w)=\dim I$, and we obtain \ref{item:three}.
\end{proof}

\begin{lemma}
\label{lemma:traceidentity}
Let $\phi,F$ satisfy \ref{item:one}--\ref{item:three}. Then
\[
\Tr\bigl(A_u^2[F_{x^*},F_{y^*}]\bigr)=-\phi(F_{\beta_u}A_uw),\qquad \beta_u=u\hook(x^*\wedge y^*),\qquad u\in P.
\]
\end{lemma}
\begin{proof}
We can assume that $u$ is nonzero. Choose $v$ in $P$ such that $x\wedge y=u\wedge v$, and let $\{\gamma,\beta\}$ be the basis of $P^*$ dual to $\{u,v\}$. Then $\beta=\beta_u$, so $[F_\gamma,F_\beta]=[F_{x^*},F_{y^*}]$, and \ref{item:two} gives
\[
[A_u,F_\gamma]+[A_v,F_\beta]=\id_I-\phi\otimes w.
\]
Since $A_u$ and $A_v$ commute, for every real $t$ we obtain
\[
[A_u+tF_\beta,A_v-tF_\gamma]=t(\phi\otimes w-\id_I)+t^2[F_\gamma,F_\beta].
\]  
A product $M_1^2[M_1,M_2]=-[M_1^2M_2,M_1]$ is traceless.  Therefore, the trace of the product of $(A_u+tF_\beta)^2$ with the right-hand side is zero for all $t$; taking the coefficient of $t^2$, we find
\[
\Tr\bigl(A_u^2[F_\gamma,F_\beta]\bigr)+\phi(A_uF_\beta w)+\phi(F_\beta A_uw)-2\Tr(A_uF_\beta)=0.
\]
Here $\phi\circ A_u$ is zero by~\ref{item:one}, and the trace of $A_uF_\beta$ is zero by~\ref{item:three}.
\end{proof}

Let $g$ be a metric on $\g$. In order to decompose $f_g$ as in \eqref{eqn:components}, we choose  $P$ by taking a complement of $I^\perp\cap I$ in $I^\perp$ and extending it to a complement of $I$ in $\g$, so that 
\begin{equation}
\label{eqn:compatibleP}
I^\perp=(I^\perp\cap I)+(I^\perp\cap P).
\end{equation}
\begin{proposition}
\label{prop:metric}
Let $\g$ be a nilpotent Lie algebra containing an abelian ideal $I$ of codimension two,  $g$  a metric, and  $P$  a complement of $I$ in $\g$ satisfying \eqref{eqn:compatibleP}. Let $\phi,F$ represent $f_g$ by \eqref{eqn:components}. Then:
\begin{enumerate}
\item $\phi\circ[F_{x^*},F_{y^*}]=0$;
\item if $[F_{x^*},F_{y^*}]\neq0$, then $\phi\circ F_{x^*}$ and $\phi\circ F_{y^*}$ are linearly dependent.
\end{enumerate}
\end{proposition}
\begin{proof}
Since $P^*$ is the annihilator of $I$, the map $\beta\mapsto\beta^\sharp$ is an isomorphism of $P^*$ onto $I^\perp$. Let $\pi\colon\g\to I$ be the projection along $P$, and let $(\ad z)^*$ denote the adjoint of $\ad z$ relative to $g$. We claim that, for $q$ in $I$ and $\beta$ in $P^*$,
\[
F_\beta q=\pi\bigl((\ad\beta^\sharp)^*q\bigr),\qquad \phi(q)=g\bigl(q,[(x^*)^\sharp,(y^*)^\sharp]\bigr).
\]
Indeed, let $\nu=(\beta\wedge\eta)\otimes q$, with $\eta$ in the annihilator of $P$; then $\nu$ is in $V_I$, and $f_g(\nu)=\eta(F_\beta q)$ by \eqref{eqn:components}. On the other hand, \eqref{eqn:ellg} gives
\[
f_g(\nu)=-dq^\flat(\beta^\sharp,\eta^\sharp)=g(q,[\beta^\sharp,\eta^\sharp])=\eta\bigl((\ad\beta^\sharp)^*q\bigr).
\]
Since $\eta$ is arbitrary, this proves the first formula; the second is obtained in the same way from $\nu=(x^*\wedge y^*)\otimes q$.

If $I$ is nondegenerate, then $I^\perp=P$ and $\pi$ is the orthogonal projection, so for $q_1$, $q_2$ in $I$
\[
g(F_\beta q_1,q_2)=g\bigl((\ad\beta^\sharp)^*q_1,q_2\bigr)=g(q_1,A_{\beta^\sharp}q_2).
\]
Hence $F_\beta$ is the adjoint of $A_{\beta^\sharp}$ relative to $g|_I$. Since the $A_u$ commute, so do the $F_\beta$; in particular, $\phi\circ[F_{x^*},F_{y^*}]$ is zero.

If $I$ is degenerate, let $N=I\cap I^\perp$ and fix a nonzero $\beta$ in $P^*$ such that $\beta^\sharp$ lies in $N$. We claim that
\[
F_\beta(I)\subset N,\qquad \phi|_N=0,\qquad F_\gamma|_N=0,\quad\gamma\in P^*.
\]
For the inclusion, observe that $\ad\beta^\sharp$ vanishes on $I$, because $\beta^\sharp$ lies in $I$ and $I$ is abelian; therefore, $(\ad\beta^\sharp)^*$ takes values in $I^\perp$, which $\pi$ maps to $N$ by \eqref{eqn:compatibleP}. For the other two, recall that $N$ is orthogonal to $I$, which contains $[\g,\g]$. Thus, for $q$ in $N$ the formula for $\phi$ gives $\phi(q)=0$, and $(\ad\gamma^\sharp)^*q$ is zero, because its product with any $z$ in $\g$ is $g(q,[\gamma^\sharp,z])$.

It follows that $\phi\circ F_\beta$ and $F_\gamma F_\beta$ are zero for every $\gamma$ in $P^*$. Since $\beta$ is nonzero, $\phi\circ F_{x^*}$ and $\phi\circ F_{y^*}$ are linearly dependent. Since $P^*$ has dimension two, every commutator of two of the $F_\gamma$ is a multiple of $[F_\beta,F_\gamma]=F_\beta F_\gamma$ for some $\gamma$; this is annihilated by $\phi$.
\end{proof}

\section{The counterexamples}
\label{sec:counterexamples}
In this section we prove our main theorem, constructing characteristically nilpotent Lie algebras $\g_n$ which admit no Einstein metric of nonzero scalar curvature.

Fix an integer $n\geq3$, and let $I$ be a real vector space of dimension $n+3$ with a basis $e_1,\dotsc,e_{n+3}$; let $e^1,\dotsc,e^{n+3}$ be the dual basis. Define endomorphisms $A_x$, $A_y$ by
\[
A_y=\sum_{i=3}^{n+2}e^i\otimes e_{i+1},\qquad
A_x=A_y^{n-1}+e^1\otimes e_2+e^2\otimes e_{n+3}.
\]
Since $n\geq3$, this gives
\begin{equation}
\label{eqn:products}
A_xA_y=A_yA_x=A_y^n=e^3\otimes e_{n+3},\qquad A_x^2=e^1\otimes e_{n+3}.
\end{equation}
We view $I$ as an abelian Lie algebra, and define $\g_n$ by two successive semidirect products,
\[
\g_n=\bigl(I\rtimes\Span{e_0}\bigr)\rtimes\Span{e_{-1}},
\]
where, denoting by $e^{-1},e^0,\dotsc,e^{n+3}$ the basis of $\g_n^*$ dual to $e_{-1},e_0,\dotsc,e_{n+3}$,
\[\ad(e_0)|_I=A_y, \quad \ad (e_{-1})=A_x + e^0\otimes (e_1+e_3);\]
this defines a Lie algebra because $A_x$ and $A_y$ commute and $I$ is abelian. Thus, $\g_n$ has dimension $n+5$, and $I$ is an abelian ideal of codimension two. The Lie algebra $\g_n$ is nilpotent, because $\ad\g_n$ consists of strictly lower triangular matrices in the basis $\{e_{-1},\dotsc,e_{n+3}\}$.

Let $P$ be a complement of $I$ in $\g_n$, and let $x$, $y$ be the elements of $P$ congruent to $e_{-1}$, $e_0$ modulo $I$. They form a basis of $P$, and they act on $I$ as $A_x$ and $A_y$, because $I$ is abelian; thus, the notation is consistent with Section~\ref{sec:ideal}. The dual basis $\{x^*,y^*\}$ of $P^*$, viewed as the annihilator of $I$, is also dual to $\{e_{-1},e_0\}$, so it does not depend on $P$. In the notation of Section~\ref{sec:ideal} we have
\[
w=[x,y]\in e_1+e_3+U,\quad U=A_xI+A_yI=\Span{e_2,e_4,\dotsc,e_{n+3}}.
\]

\begin{lemma}
\label{lemma:derivations}
Every derivation of $\g_n$ is nilpotent.
\end{lemma}
\begin{proof}
Let $D$ be a derivation of $\g_n$. Since $D$ preserves $[\g_n,\g_n]$, it preserves its centralizer $I$, so we can consider its diagonal components $D'\in I^*\otimes I$ and $D''\in P^*\otimes P$ relative to $\g_n=I\oplus P$.
Applying $D$ to $[u,q]$, with $u$ in $P$ and $q$ in $I$, and to $[x,y]=w$, we obtain
\begin{equation}
\label{eqn:blocks}
[D',A_u]=A_{D''u},\qquad D'w\equiv\Tr(D'')w\pmod U.
\end{equation}
We claim that $D''$ is zero. By~\eqref{eqn:products}, $A_xA_y=A_y^n$; taking the commutator with $D'$, we find
\begin{equation}
\label{eqn:commuting}
A_{D''x}A_y+A_xA_{D''y}=nA_{D''y}A_y^{n-1}.
\end{equation}
Evaluating at $e_1$ gives $A_xA_{D''y}e_1=0$. As $A_x^2e_1$ is nonzero, this implies that $D''y=\lambda y$ for some real $\lambda$, and \eqref{eqn:commuting} becomes $A_{D''x}A_y=(n-1)\lambda A_xA_y$. Since $A_xA_y$ and $A_y^2$ are linearly independent, we obtain $D''x=(n-1)\lambda x$. By~\eqref{eqn:blocks},
\[
[D',A_x]=(n-1)\lambda A_x,\qquad [D',A_y]=\lambda A_y,\qquad D'w\in\Span{w}+U.
\]
Now $A_x^2$ and $A_xA_y$ vanish on $U$ and map $w$ to $e_{n+3}$, so $A_x^2-A_xA_y$ vanishes at both $w$ and $D'w$. Therefore,
\[
0=[D',A_x^2-A_xA_y]w=\bigl(2(n-1)\lambda A_x^2-n\lambda A_xA_y\bigr)w=(n-2)\lambda e_{n+3}.
\]
Since $n\neq2$, $\lambda$ is zero, and so is $D''$.

By~\eqref{eqn:blocks}, $D'$ commutes with $A_x$ and $A_y$, and $D'w$ lies in $U$; hence $D'e_{n+3}=D'A_x^2w=A_x^2D'w=0$. Over $\C$, each generalized eigenspace of $D'$ is invariant under the commuting nilpotent endomorphisms $A_x$ and $A_y$, so it contains a nonzero vector in their common kernel, which is spanned by $e_{n+3}$. Thus, zero is the only eigenvalue of $D'$. Since $D''=0$, this implies that $D$ is nilpotent.
\end{proof}

It remains to show that $\g_n$ does not admit Einstein metrics of nonzero scalar curvature. Let $\phi$ in $I^*$ and a linear map $F\colon P^*\to\End(I)$ satisfy \ref{item:one}--\ref{item:three}. Then $\phi$ vanishes on $U$ and $\phi(w)=n+3$ by taking traces in~\ref{item:two}, so
\begin{equation}
\label{eqn:phi}
\phi=se^3-te^1,\qquad t=-\phi(e_1),\quad s=n+3+t.
\end{equation}
Lemma~\ref{lemma:traceidentity} expresses the traces of $A_u^2[F_{x^*},F_{y^*}]$ through the values of $\phi\circ F_{x^*}$ and $\phi\circ F_{y^*}$ at $A_xw$ and $A_yw$. Since $A_x$ maps $U$ into $\Span{e_{n+3}}$, we have $A_xw\equiv e_2+e_{n+2}$ modulo $\Span{e_{n+3}}$; we therefore compute these functionals at $e_2$, $e_{n+2}$ and $e_{n+3}$.
\begin{lemma}
\label{lemma:sum}
Let $\phi$, $F$ satisfy \ref{item:one}--\ref{item:three}, and let $s,t$ be as in~\eqref{eqn:phi}. Then $t>\tfrac32(n+3)$,
\begin{gather*}
\phi(F_{x^*}e_{n+3})=\phi(F_{y^*}e_{n+3})=\phi(F_{y^*}e_{n+2})=0,\qquad
\phi(F_{x^*}e_2)=-(n+2)t,\\
\phi(F_{x^*}e_{n+2})+\phi(F_{y^*}e_2)=s(2t-n-1).
\end{gather*}
\end{lemma}
\begin{proof}
In order to bound $t$ from below, we choose a diagonal endomorphism $E$ of $\g_n$ such that $E\cdot\mu$ only contains one term. Let
\begin{gather*}
Ee_{-1}=(n-1)e_{-1},\qquad Ee_0=e_0,\qquad Ee_1=2e_1,\qquad Ee_2=(n+1)e_2,\\
Ee_i=(n+i-3)e_i,\qquad 3\leq i\leq n+3,
\end{gather*}
so that $[E,A_x]=(n-1)A_x$ and $[E,A_y]=A_y$. Since 
\begin{equation}
\label{eqn:mu}
\mu=e^{-1}\wedge e^0\otimes (e_1+e_3)+e^{-1}\wedge A_x+e^0\wedge A_y ,
\end{equation}
the weights of $E$ cancel out on the last two terms, yielding
\[E\cdot\mu = -ne^{-1}\wedge e^0\otimes (e_1+e_3) + e^{-1}\wedge e^0\otimes E(e_1+e_3)
=(2-n)e^{-1}\wedge e^0\otimes e_1.
\]
Defining $f$ from $\phi$ and $F$ as in \eqref{eqn:components}, Lemma~\ref{lemma:linear} implies
\[\Tr E=f(E\cdot \mu)=(2-n)\phi(e_1)=(n-2)t;\]
on the other hand 
\[\Tr E\geq\sum_{i=3}^{n+3}(n+i-3)=\frac32n(n+1)>\frac32(n-2)(n+3),\]
giving $t>\frac32(n+3)$.

The images of $A_xF_{x^*}$ and $A_yF_{y^*}$ are contained in $U$; thus,~\ref{item:two} gives
\[
F_{x^*}A_xq+F_{y^*}A_yq\equiv\phi(q)w-q\pmod U,\qquad q\in I.
\]
Since $\phi$ vanishes on $U$, the right-hand side lies in $U$ when $q$ does. Taking $q$ equal to $e_2$ and $e_{n+2}$ gives $F_{x^*}e_{n+3},F_{y^*}e_{n+3}\in U$. Taking $q=e_{n+1}$ then gives $F_{y^*}e_{n+2}\in U$, since $A_xe_{n+1}$ is a multiple of $e_{n+3}$.
This proves that $\phi\circ F_{x^*}$ and $\phi\circ F_{y^*}$ vanish at $e_{n+3}$, and that $\phi(F_{y^*}e_{n+2})$ is zero. For $q=e_1$ we obtain
\[
F_{x^*}e_2\equiv-e_1-tw\pmod U.
\]
Applying $\phi$ gives $\phi(F_{x^*}e_2)=-(n+2)t$.

To prove the last equality, we apply Lemma~\ref{lemma:linear} to an endomorphism $D$ such that $D\cdot\mu$ contains the terms $x^*\wedge(\phi\otimes e_{n+2})$ and $y^*\wedge(\phi\otimes e_2)$, on which $f$ takes the values $\phi(F_{x^*}e_{n+2})$ and $\phi(F_{y^*}e_2)$. We view $e^1,\dotsc,e^{n+3}$ as elements of $\g_n^*$ that vanish on $P$, and set
\[D= -sx^*\otimes x +ty^*\otimes x + (e^2+e^4)\otimes (se_2-te_{n+2});\]
then
\begin{gather*}
[D,A_x]=e^1\otimes (se_2-te_{n+2})-s(e^2+e^4)\otimes e_{n+3},\\ [D,A_y]=e^3\otimes (se_2-te_{n+2}) + t(e^2+e^4)\otimes e_{n+3}. 
\end{gather*}
With $x^*$, $y^*$ in place of $e^{-1}$, $e^0$, the expression \eqref{eqn:mu} remains valid except that $x^*\wedge y^*\otimes w$ replaces $e^{-1}\wedge e^0\otimes (e_1+e_3)$, giving
\begin{multline*}    
D\cdot \mu = sx^{*}\wedge y^*\otimes w + x^*\wedge y^*\otimes Dw+(sx^{*}-ty^*)\wedge A_x+x^{*}\wedge [D,A_x]+y^*\wedge [D,A_y]\\
=x^*\wedge y^*\otimes(sw+Dw)+x^*\wedge(\phi\otimes e_{n+2}+2se^1\otimes e_2)
+y^*\wedge(\phi\otimes e_2-2te^3\otimes e_{n+2}).
\end{multline*}
Since $D$ is traceless, Lemma~\ref{lemma:linear} gives
\[0=f(D\cdot\mu)=\phi(sw+Dw) + \phi(F_{x^*}e_{n+2})+2se^1(F_{x^*}e_2)+\phi(F_{y^*}e_2)-2te^3(F_{y^*}e_{n+2}).\]
By the first part of the proof, $F_{x^*}e_2\equiv-e_1-tw$ and $F_{y^*}e_{n+2}\equiv0$ modulo $U$; moreover $D(I)\subset U$, hence $\phi(Dw)=0$. Thus
\[0=\phi(sw+F_{x^*}e_{n+2}+F_{y^*}e_2)+2s(-t-1)=s(n+3-2t-2)+\phi(F_{x^*}e_{n+2}+F_{y^*}e_2),\]
which is what we had to prove.
\end{proof}

We now show that the conditions of Proposition~\ref{prop:metric} are incompatible with \ref{item:one}--\ref{item:three}.
\begin{lemma}
\label{lemma:signs}
Let $\phi$, $F$ satisfy \ref{item:one}--\ref{item:three}, and suppose that $\phi\circ[F_{x^*},F_{y^*}]$ is zero. Then $[F_{x^*},F_{y^*}]\neq0$ and $\phi\circ F_{x^*}$, $\phi\circ F_{y^*}$ are linearly independent.
\end{lemma}
\begin{proof}
Let
\[
C=[F_{x^*},F_{y^*}],\qquad k=\phi(F_{x^*}e_{n+2}),\qquad h=\phi(F_{y^*}e_2).
\]
Since $A_xw\equiv e_2+e_{n+2}$ modulo $\Span{e_{n+3}}$, Lemma~\ref{lemma:sum} gives
\[
\phi(F_{y^*}A_xw)=h,\qquad \phi(F_{x^*}A_xw)=k-(n+2)t.
\]
Since $\phi\circ A_x$ and $\phi\circ A_y$ are zero and $\phi(w)=n+3$, composing~\ref{item:two} with $\phi$ and evaluating at $w$ we obtain
\[
\phi(F_{x^*}A_xw)+\phi(F_{y^*}A_yw)=(n+3)(n+2).
\]
Both sides of the identity in Lemma~\ref{lemma:traceidentity} are quadratic in $u$. Taking $u=x$ gives $\Tr(A_x^2C)=-h$; polarizing, we obtain
\[\begin{split}
2\Tr(A_xA_yC)&=\phi(F_{x^*}A_xw)-\phi(F_{y^*}A_yw)\\
&=2\phi(F_{x^*}A_xw)-(n+3)(n+2)=2(k-c),\qquad 
\end{split}\]
with $c=(n+2)\bigl(t+\tfrac12(n+3)\bigr)$. 

By~\eqref{eqn:products} and \eqref{eqn:phi}, 
\[\phi\otimes e_{n+3}=(se^3-te^1)\otimes e_{n+3}=sA_xA_y-tA_x^2;\] composing with $C$ and taking the trace, since $\phi\circ C$ is zero we obtain
\[
0=\phi(Ce_{n+3})=s(k-c)+th,
\]
whereas $k+h=s(2t-n-1)$ by Lemma~\ref{lemma:sum}. If $h$ vanished, these equalities would give $c=s(2t-n-1)$; if $k$ vanished, $c=t(2t-n-1)$. Both are impossible: since $t>\frac32(n+3)$,
\[
c=(n+2)\bigl(t+\tfrac12(n+3)\bigr)<\tfrac43(n+2)t<t(2t-n-1)<s(2t-n-1).
\]
Thus $h$ and $k$ are nonzero. In particular $\Tr(A_x^2C)=-h$ is nonzero, so $C=[F_{x^*},F_{y^*}]$ is nonzero. Since $\phi(F_{y^*}e_{n+2})=0$, evaluating at $e_2$ and $e_{n+2}$ shows that $\phi\circ F_{x^*}$ and $\phi\circ F_{y^*}$ are linearly independent.
\end{proof}

\begin{theorem}
In every dimension greater than seven there exists a real characteristically nilpotent Lie algebra that does not admit a left-invariant Einstein metric of nonzero scalar curvature, of any signature.
\end{theorem}
\begin{proof}
The Lie algebra $\g_n$ has dimension $n+5\geq8$, and it is characteristically nilpotent by Lemma~\ref{lemma:derivations}. Suppose that $\g_n$ has an Einstein metric $g$ with nonzero scalar curvature; up to rescaling, we can assume $2\ric=g$. Choose a complement $P$ satisfying \eqref{eqn:compatibleP}, and let $\phi,F$ represent $f_g$ by~\eqref{eqn:components}. By Proposition~\ref{prop:trace} and Lemma~\ref{lemma:linear}, \ref{item:one}--\ref{item:three} are satisfied. By the first part of Proposition~\ref{prop:metric}, $\phi\circ[F_{x^*},F_{y^*}]$ is zero; then Lemma~\ref{lemma:signs} implies that $[F_{x^*},F_{y^*}]\neq0$, and $\phi\circ F_{x^*}$, $\phi\circ F_{y^*}$ are linearly independent. This contradicts the second part of the proposition.
\end{proof}
\medskip
\textbf{AI declaration.} The examples presented here were discovered by Astra 6.3. The author also used Fable 5.2 and Opus 5.6 to verify the results and assist him in the writing.

\medskip
\small\noindent Dipartimento di Matematica, Università di Pisa, largo Bruno Pontecorvo 5, 56127 Pisa, Italy.

\end{document}